\documentclass[11pt,a4paper]{article}
\usepackage[T1]{fontenc}
\usepackage[utf8]{inputenc}
\usepackage{lmodern}
\usepackage[margin=2.7cm]{geometry}
\usepackage{amsmath,amssymb,amsthm}
\usepackage{enumitem}
\usepackage{tikz}
\usepackage[colorlinks=true,linkcolor=blue!45!black,citecolor=blue!45!black,urlcolor=blue!45!black]{hyperref}

\theoremstyle{plain}
\newtheorem{thm}{Theorem}[section]
\newtheorem{prop}[thm]{Proposition}
\newtheorem{lem}[thm]{Lemma}
\newtheorem{cor}[thm]{Corollary}
\theoremstyle{definition}
\newtheorem{defn}[thm]{Definition}
\theoremstyle{remark}
\newtheorem{rem}[thm]{Remark}

\newcommand{\Lk}{\operatorname{Lk}}
\newcommand{\inte}{\operatorname{int}}
\newcommand{\dbl}[1]{#1^{\ast}}
\newcommand{\bd}{\partial}

\title{There is no algorithm which decides whether the boundary of a hyperbolic group is simply connected}
\author{Panagiotis Tselekidis}
\date{\today}

\begin{document}
\maketitle

\begin{abstract}
We show that there is no algorithm which, given a finite presentation of a hyperbolic group $G$,
decides whether the Gromov boundary $\bd G$ is simply connected. This gives a negative answer, for
$n=1$, to a question of Epstein, who asked whether one can decide if the $n$-th homotopy group of the
boundary of a hyperbolic group is trivial. The problem is undecidable even for one-ended
right-angled Coxeter groups with boundary of dimension at most two.
\end{abstract}

%=====================================================================
\section{Introduction}

Let $G$ be a hyperbolic group. Many properties of $G$ and of its Gromov boundary $\bd G$ can be read
off algorithmically from a finite presentation of $G$. For example, by an unpublished theorem of
Gerasimov one can compute the number of ends of $G$ (see also \cite{DG}), and so one can decide whether $\bd G$ is
connected. The following question of Epstein is discussed in \cite{PT}.

\medskip
\noindent\textbf{Question (Epstein).} \emph{Does there exist an algorithm which decides whether the
$n$-th homotopy group of the boundary of a hyperbolic group is trivial?}

\medskip
For $n=0$ the answer is positive, by Gerasimov's theorem. We show that it is negative for $n=1$.

\begin{thm}\label{thm:main}
There is no algorithm which takes as input a finite presentation of a one-ended hyperbolic group $G$
and decides whether $\pi_1(\bd G)=0$. This remains true if the input is restricted to the standard
presentations of one-ended hyperbolic right-angled Coxeter groups $G$ with $\dim\bd G\le2$.
\end{thm}

Theorem \ref{thm:main} follows from the unsolvability of the triviality problem for finitely
presented groups and from the following construction.

\begin{thm}\label{thm:constr}
There is an algorithm which takes as input a finite presentation of a group $Q$ and produces a finite
simplicial complex $L$ of dimension two, such that the right-angled Coxeter group $W_L$ with nerve $L$ is hyperbolic
and one-ended, and
\[
\pi_1(\bd W_L)=0\quad\Longleftrightarrow\quad Q\ \text{is trivial.}
\]
\end{thm}

The passage from $L$ to the boundary is provided by the following result of \cite{T}, which
is based on a theorem of Davis and Meier \cite{DM}. For a closed simplex $\sigma$ of a simplicial complex $L$ we
denote by $L-\sigma$ the complement of $\sigma$ in $L$.

\begin{thm}[{\cite[Theorem 1.2]{T}}]\label{thm:T}
Let $W$ be a one-ended hyperbolic Coxeter group with nerve $L$. Then $\bd W$ is simply connected if
and only if $L-\sigma$ is simply connected for every simplex $\sigma$ of $L$, including
$\sigma=\emptyset$. This is also equivalent to $W$ being simply connected at infinity.
\end{thm}

So we need a complex $L$ with $\pi_1(L)\cong Q$ such that the removal of a simplex does not create new
elements of the fundamental group. We achieve this by \emph{doubling the vertices} of a complex $X$ with $\pi_1(X)\cong Q$: after
a simplex has been removed, its twin can still be used to fill loops.

\begin{cor}\label{cor:sci}
There is no algorithm which decides whether a one-ended hyperbolic group, given by a finite
presentation, is simply connected at infinity.
\end{cor}

\noindent\textbf{Relation with \cite{PT}.} In \cite{PT} a procedure is described which, given a
one-ended hyperbolic group $G$ whose boundary has no $\pi_1$-puncture-points, terminates if and only if $\bd G$
is simply connected. By \cite[Theorem 1.1]{T}, simply connected boundaries of one-ended hyperbolic Coxeter
groups have no $\pi_1$-puncture-points. So Theorem \ref{thm:main} shows that this procedure cannot
be replaced by an algorithm which terminates in all cases and gives the answer ``yes'' or ``no'': the property $\pi_1(\bd G)=0$ can be
confirmed, but there is no general way to refute it.

%=====================================================================
\section{Preliminaries}

A space is \emph{simply connected} if it is non-empty, path connected and has trivial fundamental
group. All simplicial complexes here are finite. We do not distinguish between a complex and its
geometric realisation. Simplices are closed ($\inte\tau$ is the open simplex). A subdivision is a
subdivision in the usual sense: every simplex of the subdivision is linearly embedded in a simplex of the original
complex. A subcomplex is \emph{full} if it contains every simplex all of whose vertices it contains. For a subcomplex $A$ of $Y$ we write $Y-A$ for the set of all points of $Y$ which do not lie in $A$. This is an
open subset of $Y$, and in general not a subcomplex. We
shall use the following standard fact.

\begin{lem}\label{lem:full}
Let $A$ be a full subcomplex of $Y$, and let $Z$ be the full subcomplex of $Y$ spanned by the vertices
which are not in $A$. Then $Y-A$ deformation retracts onto $Z$.
\end{lem}

A simplicial complex is \emph{flag} if every finite set of pairwise adjacent vertices spans a simplex. It is
\emph{flag-no-square} if in addition every cycle of length four has a diagonal. Here a diagonal is an edge of the complex which joins two
opposite vertices of the cycle; it does not matter whether the cycle bounds a disc in the complex. The right-angled Coxeter group $W_L$
of a flag complex $L$ is generated by the vertices of $L$, with the relations $v^2=1$ for all vertices and
$(vw)^2=1$ for all edges $\{v,w\}$. Its nerve is $L$. We need the following results.

\begin{thm}\label{thm:facts}
\begin{enumerate}[label=\textup{(\roman*)},itemsep=0pt]
\item \textup{(Dranishnikov \cite[Proposition 2.1]{Dr}; see \cite[Section 2]{PS})} Every simplicial complex of dimension two has a flag-no-square
subdivision.
\item \textup{(Moussong \cite{Mou}, Gromov; see \cite[Corollary 5.3]{PS})} Let $L$ be flag. Then $W_L$ is hyperbolic
if and only if $L$ is flag-no-square.
\item \textup{(Davis--Meier \cite[Corollary 4.2]{DM})} An infinite Coxeter group with nerve $L$ is one-ended if and only
if $L-\sigma$ is path connected for every simplex $\sigma$ of $L$, including $\sigma=\emptyset$.
\end{enumerate}
\end{thm}

%=====================================================================
\section{The complex $X$}

For a vertex $v$ of a simplicial complex $X$ let $\Lk_X(v)$ be its link.

\begin{lem}\label{lem:X}
There is an algorithm which, given a finite presentation of a group $Q$, produces a finite connected
simplicial complex $X$ of dimension two with $\pi_1(X)\cong Q$, such that the link of every vertex of $X$ is a
connected graph with at least one edge.
\end{lem}

\begin{proof}
Let $\langle S\mid R\rangle$ be the given presentation. We may assume that no relator is the empty word, and that
$S\neq\emptyset$, since otherwise we may take $\langle s\mid s\rangle$. For all $s,t\in S$, including $s=t$, we add the
relator $s\,t\,t^{-1}s^{-1}$. This word is trivial in the free group, so the group $Q$ does not change.

\emph{Construction of $X$.} Take the presentation complex, with vertex $p$, and subdivide every loop into three edges by two new
vertices. For $s\in S$ let $b_s$ and $e_s$ be the first and the last new vertex on the loop of $s$. The $2$-cell of a relator of
length $k$ is attached along a closed edge path with consecutive vertices $x_1,\dots,x_N$, where $N=3k$. Inside this $2$-cell we put a
polygon with new vertices $y_1,\dots,y_N$ and a new vertex $o$, and we take the triangles
\[
\{o,y_i,y_{i+1}\},\qquad\{y_i,y_{i+1},x_i\},\qquad\{y_{i+1},x_i,x_{i+1}\}\qquad(i\text{ modulo }N).
\]
Since $x_i\neq x_{i+1}$ for all $i$, and all vertices inside the $2$-cells are pairwise distinct, this defines a simplicial complex
$X$. It is finite, connected and of dimension two, and $\pi_1(X)\cong Q$.

\emph{Links.} The link of $o$ is the cycle $y_1,\dots,y_N$. The link of $y_i$ is the cycle with vertices
$o$, $y_{i+1}$, $x_i$, $x_{i-1}$, $y_{i-1}$. Now let $v$ be a vertex on one of the loops. Whenever the attaching path of a $2$-cell passes through
$v=x_i$, this $2$-cell contributes to $\Lk_X(v)$ the path
\[
x_{i-1},\ y_i,\ y_{i+1},\ x_{i+1},
\]
and $\Lk_X(v)$ is the union of these paths and of the neighbours of $v$ on the loops. If $v\neq p$, then $v$ has two neighbours on
the loops, and every such path joins them. There is at least one such path, because every generator occurs in a relator. So
$\Lk_X(v)$ is connected. If $v=p$, then the neighbours of $v$ on the loops are the vertices $b_s$ and $e_s$ with $s\in S$. For all
$s,t\in S$, the relator $s\,t\,t^{-1}s^{-1}$ passes from $s$ to $t$ through $p$, and so it contributes a path from $e_s$ to $b_t$. Hence
all vertices $b_s$ and $e_s$ lie in the same component, and $\Lk_X(p)$ is connected. Clearly all links contain an edge.
\end{proof}

In particular, every edge of $X$ is contained in a triangle: if $\{v,w\}$ is an edge, then $w$ is a
vertex of the connected graph $\Lk_X(v)$, which has at least two vertices.

%=====================================================================
\section{Doubling the vertices}\label{sec:double}

\begin{defn}
Let $X$ be a simplicial complex with vertex set $V$. The \emph{double} $\dbl X$ is the simplicial complex
with vertex set $V\times\{0,1\}$ in which $\{(v_0,\varepsilon_0),\dots,(v_k,\varepsilon_k)\}$ is a simplex
if and only if $v_0,\dots,v_k$ are pairwise distinct and $\{v_0,\dots,v_k\}$ is a simplex of $X$. The \emph{twin}
of the vertex $u=(v,\varepsilon)$ is $\bar u=(v,1-\varepsilon)$.
\end{defn}

\begin{figure}[ht]
\centering
\begin{tikzpicture}[scale=0.95]
 % edge -> square
 \draw[thick] (-6.4,-0.6) -- (-5.2,0.6);
 \fill (-6.4,-0.6) circle (1.8pt) (-5.2,0.6) circle (1.8pt);
 \draw[-latex] (-4.8,0) -- (-4.2,0);
 \draw[thick] (-3.7,0) -- (-2.8,0.9) -- (-1.9,0) -- (-2.8,-0.9) -- cycle;
 \foreach \p in {(-3.7,0),(-1.9,0)} \fill \p circle (1.8pt);
 \foreach \p in {(-2.8,0.9),(-2.8,-0.9)} \fill[white,draw=black] \p circle (1.8pt);
 \node at (-4.2,-1.5) {\footnotesize edge and its double};
 % triangle -> octahedron
 \fill[blue!10] (0.2,-0.6) -- (1.6,-0.6) -- (0.9,0.65) -- cycle;
 \draw[thick] (0.2,-0.6) -- (1.6,-0.6) -- (0.9,0.65) -- cycle;
 \draw[-latex] (2.0,0) -- (2.6,0);
 \begin{scope}[xshift=4.6cm]
  \coordinate (N) at (0,1.35); \coordinate (Sx) at (0,-1.35);
  \coordinate (A) at (-1.35,0.05); \coordinate (B) at (0.35,-0.4);
  \coordinate (Ab) at (1.35,-0.05); \coordinate (Bb) at (-0.35,0.4);
  \fill[blue!10] (N) -- (A) -- (Sx) -- (Ab) -- cycle;
  \fill[red!18] (N) -- (A) -- (B) -- cycle;
  \draw[densely dashed] (A) -- (Bb) -- (Ab) (N) -- (Bb) -- (Sx);
  \draw[thick] (N) -- (A) -- (Sx) -- (Ab) -- cycle;
  \draw[thick] (A) -- (B) -- (Ab) (N) -- (B) -- (Sx);
  \foreach \p in {N,Sx,A,Ab,B,Bb} \fill (\p) circle (1.8pt);
  \node[above] at (N) {\footnotesize $u$}; \node[below] at (Sx) {\footnotesize $\bar u$};
  \node[left] at (A) {\footnotesize $v$}; \node[right] at (Ab) {\footnotesize $\bar v$};
  \node[below right] at (0.3,-0.33) {\footnotesize $w$}; \node[above left] at (-0.27,0.33) {\footnotesize $\bar w$};
  \node at (-0.33,0.4) {};
 \end{scope}
 \node at (2.6,-2.05) {\footnotesize triangle and its double};
\end{tikzpicture}
\caption{Doubling the vertices. If the red triangle $\{u,v,w\}$ is removed from the octahedron, its boundary
still bounds a disc, which consists of the other seven triangles.}\label{fig:double}
\end{figure}
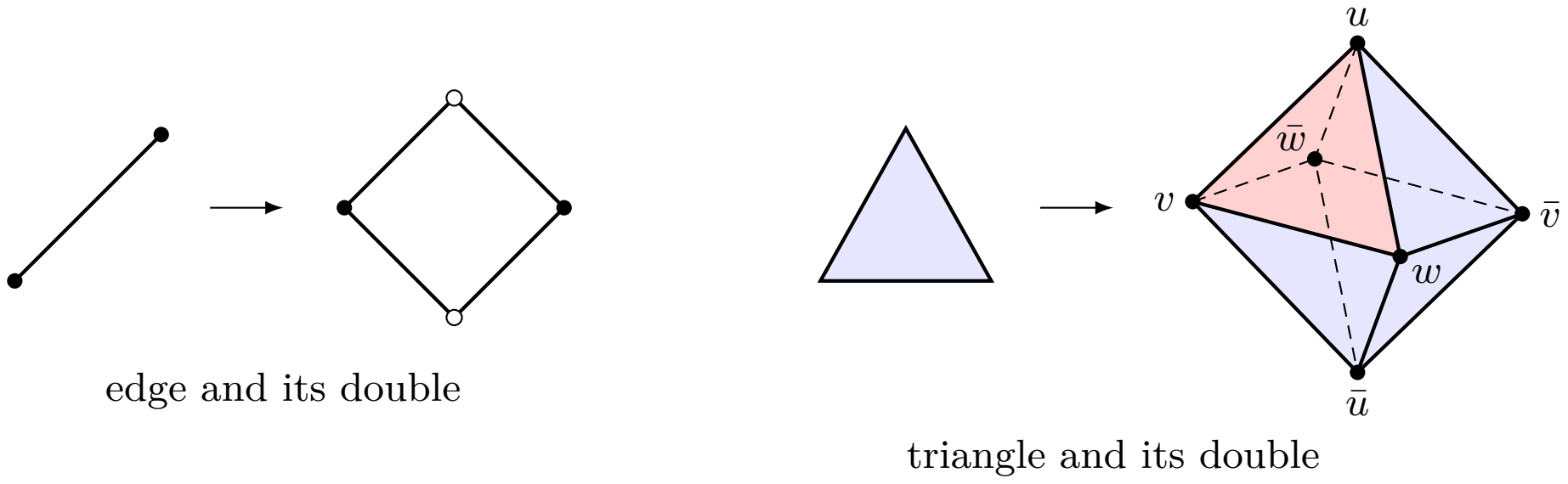

So $\dim\dbl X=\dim X$, and observe that $\Lk_{\dbl X}(v,\varepsilon)=\dbl{\Lk_X(v)}$. In particular, a vertex and its twin
have the same link. For example, the double of an edge is a square, and the double of a triangle is the boundary of an octahedron
(Figure \ref{fig:double}).

\begin{lem}\label{lem:graph}
If $\Gamma$ is a connected graph with at least one edge, then $\dbl\Gamma$ is connected.
\end{lem}

\begin{proof}
If $\{a,b\}$ is an edge of $\Gamma$, then $(a,0)$ and $(a,1)$ are both adjacent to $(b,0)$ and to $(b,1)$. Hence
all vertices lying over $a$ and $b$ are in the same component, and the claim follows since $\Gamma$ is connected.
\end{proof}

\begin{lem}\label{lem:pi1}
Let $X$ be connected and suppose that every vertex link of $X$ is a connected graph with at least one edge. Then the
projection $\dbl X\to X$, $(v,\varepsilon)\mapsto v$, induces an isomorphism $\pi_1(\dbl X)\cong\pi_1(X)$.
\end{lem}

\begin{proof}
Clearly $\dbl X$ is connected. The simplicial map $s\colon X\to\dbl X$, $v\mapsto(v,0)$, is a section of the projection. So it is enough to
show that $s$ is surjective on $\pi_1$. Let $\alpha$ be a closed edge path in $\dbl X$ based at a
vertex $(v_0,0)$, and suppose that it passes through a vertex $(v,1)$. Let $a$ and $b$ be the
vertices before and after it. They lie in $\Lk_{\dbl X}(v,1)=\dbl{\Lk_X(v)}$, which is connected by Lemma
\ref{lem:graph}. Let $a=y_0,y_1,\dots,y_k=b$ be an edge path in this link. The twins $(v,0)$ and $(v,1)$ have the same link,
so this path belongs to both $\Lk_{\dbl X}(v,0)$ and $\Lk_{\dbl X}(v,1)$. Hence, for $\varepsilon\in\{0,1\}$, the triangles
$\{(v,\varepsilon),y_{j-1},y_j\}$ show that the path $a,(v,\varepsilon),b$ is homotopic to $y_0,\dots,y_k$. So
in $\alpha$ we may replace $(v,1)$ by $(v,0)$. After finitely many such replacements $\alpha$ lies in $s(X)$.
\end{proof}

For a simplex $\tau$ of $\dbl X$ let $Z_\tau$ be the full subcomplex of $\dbl X$ spanned by the vertices which are not in $\tau$.

\begin{lem}\label{lem:fold}
For every simplex $\tau$ of $\dbl X$ there is a retraction $\dbl X\to Z_\tau$. So if $\dbl X$ is path
connected, or simply connected, then so is $Z_\tau$, and so is $\dbl X-\tau$.
\end{lem}

\begin{proof}
Map every vertex $u$ of $\tau$ to its twin $\bar u$, and every other vertex to itself. As the vertices of $\tau$ have distinct
first coordinates, $\bar u\notin\tau$. The map preserves first coordinates, so it maps simplices to simplices. It is a retraction onto
$Z_\tau$. The last claim follows from Lemma \ref{lem:full}, because a simplex is a full subcomplex.
\end{proof}

%=====================================================================
\section{Removing a small simplex}

In this section $X$ is as in Lemma \ref{lem:X}, and $L$ is a subdivision of $\dbl X$. By Lemma
\ref{lem:fold} we understand the complement of a simplex of $\dbl X$. We have to deal with the simplices of $L$, which are smaller.

Every non-empty simplex $\sigma$ of $L$ is contained in some simplex of $\dbl X$. The intersection of all simplices of $\dbl X$ which contain
$\sigma$ is again a simplex of $\dbl X$. We call it the \emph{smallest} simplex of $\dbl X$ which contains $\sigma$. It is unique, and it is a
face of every simplex of $\dbl X$ which contains $\sigma$. For example, if $\sigma$ lies in an edge $\eta$ of $\dbl X$ and is not a vertex of
$\dbl X$, then the smallest simplex is $\eta$, although $\sigma$ is also contained in every triangle which contains $\eta$.

\begin{lem}\label{lem:off}
Let $U$ be a locally path connected space and $\Gamma\subseteq U$ a closed subset with empty interior. Suppose that every
$y\in\Gamma$ has an open neighbourhood $N_y$ in $U$ which is simply connected and such that $N_y\setminus\Gamma$ is
path connected. Then every loop in $U$ is homotopic in $U$ to a loop in $U\setminus\Gamma$, and every point of $U$ can be
joined in $U$ to a point of $U\setminus\Gamma$.
\end{lem}

\begin{proof}
The second claim is clear, as $U$ is locally path connected and $\Gamma$ has empty interior. Let $\alpha\colon[0,1]\to U$ be a loop. Since $\Gamma$ is
closed, the sets $N_y$ $(y\in\Gamma)$ and $U\setminus\Gamma$ form an open cover of $U$. Their preimages under $\alpha$ form an open cover of
the compact interval $[0,1]$. Let $\lambda>0$ be a Lebesgue number of this cover, and choose a subdivision $0=t_0<\dots<t_m=1$ with
$t_i-t_{i-1}<\lambda$ for all $i$. Then every $\alpha([t_{i-1},t_i])$ lies in an open set $N_i$, which is either one of the
sets $N_y$ or $U\setminus\Gamma$. Put $N_0=N_m$. For $0\le i<m$ the point $\alpha(t_i)$ lies in the open set $N_i\cap N_{i+1}$. We choose a
path $\beta_i$ in $N_i\cap N_{i+1}$ from $\alpha(t_i)$ to a point $z_i\notin\Gamma$ as follows. If $\alpha(t_i)\notin\Gamma$, let $\beta_i$ be
constant. If $\alpha(t_i)\in\Gamma$, then, since $U$ is locally path connected, there is a path connected open neighbourhood $V_i$ of $\alpha(t_i)$ with
$V_i\subseteq N_i\cap N_{i+1}$. As $\Gamma$ has empty interior, $V_i$ contains a point $z_i\notin\Gamma$, and we let $\beta_i$ be a path in $V_i$ from
$\alpha(t_i)$ to $z_i$. Finally, let $\beta_m=\beta_0$ and $z_m=z_0$. The path
$\beta_{i-1}^{-1}\cdot\alpha|_{[t_{i-1},t_i]}\cdot\beta_i$ from $z_{i-1}$ to $z_i$ lies in $N_i$. If $N_i=U\setminus\Gamma$, we keep it. If
$N_i=N_y$, it is homotopic in $N_y$, relative to its endpoints, to a path in $N_y\setminus\Gamma$, because $N_y$ is simply connected and
$N_y\setminus\Gamma$ is path connected. The concatenation of the new paths is a loop in $U\setminus\Gamma$, which is homotopic to $\alpha$.
\end{proof}

\begin{prop}\label{prop:remove}
Let $\sigma$ be a non-empty simplex of $L$, and let $\tau$ be the smallest simplex of $\dbl X$ which contains
$\sigma$. Then every point of $\dbl X-\sigma$ can be joined in $\dbl X-\sigma$ to a point of $\dbl X-\tau$, and every loop in $\dbl X-\sigma$ is
homotopic in $\dbl X-\sigma$ to a loop in $\dbl X-\tau$.
\end{prop}

\begin{proof}
If $\sigma=\tau$, then there is nothing to prove. In particular, this is the case if $\tau$ is a vertex.

\medskip
\noindent\textbf{Step 1: leaving the interior of a triangle.} Let $\dim\tau=2$, and let $\bd\tau$ be the boundary of
$\tau$. By the choice of $\tau$ the simplex $\sigma$ is not contained in $\bd\tau$. Since $\sigma$ is convex, it contains a point
$o\in\inte\tau$. For $y\in\tau\setminus\sigma$ consider the ray from $o$ through $y$. We follow this ray until it reaches the boundary of $\tau$. No point $y'$ of this ray beyond $y$
lies in $\sigma$, since otherwise $y\in[o,y']\subseteq\sigma$. So the radial projection from $o$ gives a deformation retraction of
$\tau\setminus\sigma$ onto $\bd\tau\setminus\sigma$. We extend it by the identity to a deformation
retraction of $\dbl X-\sigma$ onto $(\dbl X-\inte\tau)-\sigma$. If $\dim\tau=1$, then we do not use Step 1, and
we start directly with Step 2.

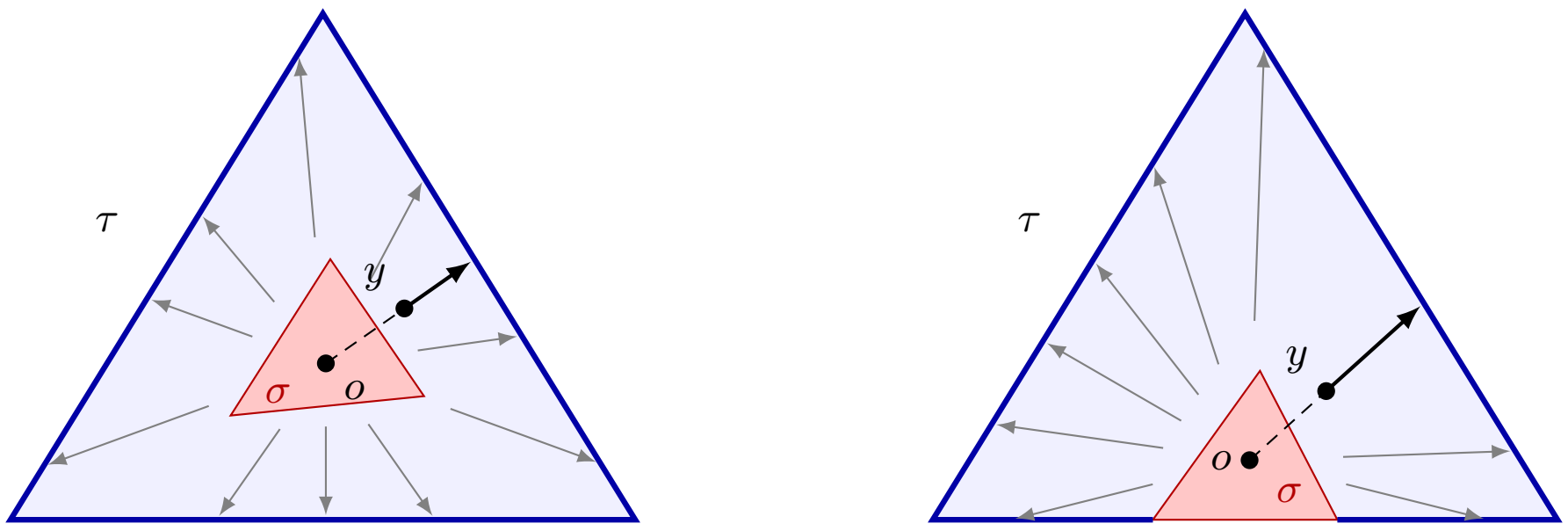
\begin{figure}[ht]
\centering
\begin{tikzpicture}[scale=1.12]
 \begin{scope}[xshift=0cm]
  \fill[blue!6] (-2.100,-1.250) -- (2.100,-1.250) -- (0.000,2.150) -- cycle;
  \filldraw[fill=red!22,draw=red!70!black] (-0.620,-0.550) -- (0.680,-0.420) -- (0.050,0.500) -- cycle;
  \draw[very thick,blue!65!black] (-2.100,-1.250) -- (2.100,-1.250) -- (0.000,2.150) -- cycle;
  \draw[gray,-latex] (0.638,-0.113) -- (1.307,-0.019);
  \draw[gray,-latex] (0.322,0.368) -- (0.668,1.019);
  \draw[gray,-latex] (-0.054,0.647) -- (-0.160,1.857);
  \draw[gray,-latex] (-0.327,0.213) -- (-0.808,0.787);
  \draw[gray,-latex] (-0.474,-0.020) -- (-1.153,0.227);
  \draw[gray,-latex] (-0.767,-0.486) -- (-1.850,-0.881);
  \draw[gray,-latex] (-0.289,-0.641) -- (-0.698,-1.225);
  \draw[gray,-latex] (0.020,-0.624) -- (0.020,-1.220);
  \draw[gray,-latex] (0.306,-0.608) -- (0.738,-1.225);
  \draw[gray,-latex] (0.858,-0.505) -- (1.838,-0.862);
  \draw[densely dashed] (0.020,-0.200) -- (0.548,0.169);
  \draw[thick,-latex] (0.548,0.169) -- (0.995,0.483);
  \fill (0.548,0.169) circle (1.7pt); \node[above left] at (0.548,0.169) {\footnotesize $y$};
  \fill (0.020,-0.200) circle (1.7pt); \node[below right] at (0.020,-0.200) {\footnotesize $o$};
  \node[red!70!black] at (-0.3,-0.4) {\footnotesize $\sigma$};
  \node at (-1.45,0.75) {\footnotesize $\tau$};
 \end{scope}
 \begin{scope}[xshift=6.2cm]
  \fill[blue!6] (-2.100,-1.250) -- (2.100,-1.250) -- (0.000,2.150) -- cycle;
  \filldraw[fill=red!22,draw=red!70!black] (-0.620,-1.250) -- (0.620,-1.250) -- (0.100,-0.250) -- cycle;
  \draw[very thick,blue!65!black] (0.620,-1.250) -- (2.100,-1.250) -- (0.000,2.150) -- (-2.100,-1.250) -- (-0.620,-1.250);
  \draw[gray,-latex] (0.659,-0.828) -- (1.784,-0.789);
  \draw[gray,-latex] (0.063,0.086) -- (0.127,1.914);
  \draw[gray,-latex] (-0.179,-0.206) -- (-0.610,1.119);
  \draw[gray,-latex] (-0.314,-0.410) -- (-1.003,0.472);
  \draw[gray,-latex] (-0.430,-0.585) -- (-1.332,-0.064);
  \draw[gray,-latex] (-0.551,-0.768) -- (-1.673,-0.611);
  \draw[gray,-latex] (0.679,-1.012) -- (1.605,-1.243);
  \draw[gray,-latex] (-0.621,-1.012) -- (-1.545,-1.243);
  \draw[densely dashed] (0.030,-0.850) -- (0.545,-0.386);
  \draw[thick,-latex] (0.545,-0.386) -- (1.179,0.185);
  \fill (0.545,-0.386) circle (1.7pt); \node[above left] at (0.545,-0.386) {\footnotesize $y$};
  \fill (0.030,-0.850) circle (1.7pt); \node[left] at (0.030,-0.850) {\footnotesize $o$};
  \node[red!70!black] at (0.3,-1.07) {\footnotesize $\sigma$};
  \node at (-1.45,0.75) {\footnotesize $\tau$};
 \end{scope}
\end{tikzpicture}
\caption{Step 1. Every point $y\in\tau\setminus\sigma$ moves away from $o$ until it reaches the boundary of $\tau$. Since $\sigma$ (red) is
convex, it does not meet $\sigma$ on its way. The result is $\bd\tau\setminus\sigma$ (blue). \emph{Left:} $\sigma$ does not meet $\bd\tau$. \emph{Right:} $\sigma$
has an edge in $\bd\tau$.}\label{fig:step1}
\end{figure}

\medskip
\noindent\textbf{Step 2: leaving the edges.} If $\dim\tau=2$, put $X'=\dbl X-\inte\tau$ and $G=\bd\tau$. If
$\dim\tau=1$, put $X'=\dbl X$ and $G=\tau$. In both cases $X'$ is a subcomplex of $\dbl X$, $G$ is a graph consisting of the edges and vertices of $\tau$, and
$X'\setminus G=\dbl X-\tau$. Let $U=X'\setminus\sigma$ and $\Gamma=G\setminus\sigma$. By Step 1 it is enough to verify the hypotheses of
Lemma \ref{lem:off} for $\Gamma$ and $U$ (where $\Gamma\subseteq U$), because $U\setminus\Gamma=\dbl X-\tau$.

\emph{Preparations.} Let $\eta$ be an edge of $\tau$. By Lemma \ref{lem:X}, the image of $\eta$ in $X$ is contained in a
triangle $\{a,b,c\}$ of $X$. So $\eta$ is contained in the two triangles of $\dbl X$ with third vertex $(c,0)$ and $(c,1)$, and at least one
of them is different from $\tau$. Thus $\eta$ is contained in at least one triangle of $X'$ if $\dim\tau=2$, and also if
$\dim\tau=1$. In particular $\Gamma$ has empty interior in $U$.

Let $u$ be a vertex of $\tau$. We claim that $\Lk_{X'}(u)\setminus G$ is non-empty and path connected, where we regard the link as a small
sphere around $u$. Put $\Lambda=\Lk_{\dbl X}(u)$. This is the double of a connected graph with at least one edge. The vertices of $\tau$
other than $u$ span a simplex $\tau_u$ of $\Lambda$, which is a vertex or an edge, and $\Lk_{X'}(u)\setminus G=\Lambda-\tau_u$. (If $\dim\tau=2$, then passing from $\dbl X$ to $X'$ removes the open edge,
and removing $G$ removes its two endpoints.) By Lemma \ref{lem:graph}, $\Lambda$ is connected. Since
$\Lambda$ is the double of a graph ($\Lambda=\Lk_{\dbl X}(u)=\dbl{\Lk_X(v)}$, where $u=(v,\varepsilon)$), we may apply Lemma \ref{lem:fold} to $\Lambda$, and we see that $\Lambda-\tau_u$ is connected as well. This proves the claim. We shall use it below
to show that $N_y\setminus\Gamma$ is path connected.

\emph{Neighbourhoods.} Let $y\in\Gamma$ and let $\eta$ be an edge of $\tau$ which contains $y$. If $y$ is a vertex, put $u=y$. Otherwise,
since $\sigma\cap\eta$ is convex and does not contain $y$, there is an endpoint $u$ of $\eta$ such that the segment $[y,u]$ is disjoint
from $\sigma$. In both cases let $I=[y,u]$, a point or a segment. The \emph{open star}
$\operatorname{St}(a)$ of a vertex $a$ is the union of the interiors of all simplices which contain $a$. Choose a subdivision of $X'$ in which $I$
is a full subcomplex, and which is so fine that the union $N_y$ of the open stars of the vertices of $I$ is disjoint from $\sigma$. Then
$N_y$ is an open neighbourhood of $y$ in $U$ which deformation retracts onto $I$. So it is contractible.

We show that $N_y\setminus\Gamma$ is path connected. Let $u=a_0,a_1,\dots,a_k$ be the consecutive vertices of the subdivision on $I$. The set
$N_y\setminus\Gamma$ is the union of the sets $\operatorname{St}(a_j)\setminus G$. The set
$\operatorname{St}(a_0)\setminus G$ is homeomorphic to $(\Lk_{X'}(u)\setminus G)\times(0,1)$, so it is path connected by the claim above. For $j\ge1$ the point $a_j$
is an interior point of $\eta$, and a small ball around $a_j$ in $X'$ is a union of half-discs, one for each triangle $T$ of $X'$ which contains
$\eta$, glued along their diameters in $\eta$. So $\operatorname{St}(a_j)\setminus G$ is the disjoint union of non-empty connected sets
$O_j^T$, one for each such $T$. The set $O_j^T$ meets $O_{j-1}^T$ if $j\ge2$, and it meets $\operatorname{St}(a_0)\setminus G$ if $j=1$, since the
open star of the edge $\{a_{j-1},a_j\}$ contains points of $\inte T$. Since $\operatorname{St}(a_0)\setminus G$ is path connected, we conclude that
$N_y\setminus\Gamma$ is path connected.

Finally, $U$ is locally path connected, as an open subset of a simplicial complex. So Lemma \ref{lem:off} applies.
\end{proof}

\begin{cor}\label{cor:L}
Let $L$ be a subdivision of $\dbl X$, and recall that $\pi_1(X)\cong Q$. Then $L-\sigma$ is path connected for every simplex $\sigma$ of $L$, including $\sigma=\emptyset$.
Moreover, $L-\sigma$ is simply connected for all $\sigma$, including $\sigma=\emptyset$, if and only if $Q$ is trivial.
\end{cor}

\begin{proof}
We first show that $L-\sigma$ is path connected. The $1$-skeleton of $\dbl X$ is the double of the $1$-skeleton of $X$, so $L=\dbl X$ is path connected
by Lemma \ref{lem:graph}. Let $\sigma\ne\emptyset$ and let $\tau$ be as in Proposition \ref{prop:remove}. By Lemma \ref{lem:fold},
$\dbl X-\tau$ is path connected. By Proposition \ref{prop:remove}, every point of $L-\sigma$ can be joined in $L-\sigma$ to a point of $\dbl X-\tau$. Hence
$L-\sigma$ is path connected.

Now we prove the second claim. By Lemma \ref{lem:pi1}, $\pi_1(L)=\pi_1(\dbl X)\cong\pi_1(X)\cong Q$. So if $L-\emptyset=L$ is simply connected, then $Q$ is trivial.
Conversely, let $Q$ be trivial. Then $L=\dbl X$ is simply connected. Let $\sigma\neq\emptyset$ and $\tau$ be as above. By Lemma \ref{lem:fold}, $\dbl X-\tau$ is simply
connected. By Proposition \ref{prop:remove}, every loop in $L-\sigma$ is homotopic in $L-\sigma$ to a loop in $\dbl X-\tau$, and so it is null-homotopic. Hence
$L-\sigma$ is simply connected.
\end{proof}

\begin{rem}\label{rem:one}
It is enough to know that $L-\sigma$ is simply connected for one simplex $\sigma$ of $L$. Indeed, let $\sigma\neq\emptyset$ and let $\tau$ be as in
Proposition \ref{prop:remove}. Since $\tau$ does not contain both a vertex and its twin, we can choose for every vertex $v$ of $X$ a vertex
$s'(v)\in\{(v,0),(v,1)\}$ which is not in $\tau$. This defines a simplicial map $s'\colon X\to\dbl X-\tau\subseteq L-\sigma$, and its composition with the
projection $\dbl X\to X$ is the identity. So $\pi_1(X)\cong Q$ embeds in $\pi_1(L-\sigma)$. Hence, if $L-\sigma$ is simply connected, then $Q$ is
trivial.
\end{rem}

%=====================================================================
\section{Proofs of the theorems}

\begin{proof}[Proof of Theorem \ref{thm:constr}]
Given a finite presentation of $Q$, construct $X$ as in Lemma \ref{lem:X} and the double $\dbl X$. By Theorem
\ref{thm:facts}(i), $\dbl X$ has a flag-no-square subdivision $L$. This subdivision is explicit: every edge is divided at its midpoint, and
every triangle is divided into ten triangles in a fixed way (see \cite[Definition 2.2 and Lemma 2.3]{PS}). So $L$ can be computed from $\dbl X$.

The group $W_L$ is hyperbolic by Theorem \ref{thm:facts}(ii). It is infinite, since $L$ is not a simplex. By Corollary \ref{cor:L} and
Theorem \ref{thm:facts}(iii) it is one-ended. By Theorem \ref{thm:T}, $\bd W_L$ is simply connected if and only if
$L-\sigma$ is simply connected for all $\sigma$, and by Corollary \ref{cor:L} this holds if and only if $Q$ is trivial. Since $\bd W_L$ is path connected, it is
simply connected if and only if $\pi_1(\bd W_L)=0$.
\end{proof}

\begin{rem}\label{rem:rational}
One can also find $L$ without using the explicit form of the subdivision. Call a subdivision of $\dbl X$ rational if all its vertices have rational
barycentric coordinates. The rational subdivisions of $\dbl X$ can be enumerated, and for each of them we can check whether it is flag-no-square. This
search terminates. Indeed, if we move the vertices of a flag-no-square subdivision slightly, inside the open simplices of $\dbl X$ which contain them,
then we obtain a rational subdivision with the same combinatorial structure.
\end{rem}

\begin{proof}[Proof of Theorem \ref{thm:main} and Corollary \ref{cor:sci}]
Suppose that there is an algorithm as in Theorem \ref{thm:main}. We apply it to the standard presentation of the group $W_L$ of Theorem \ref{thm:constr}.
Then we can decide, for every finite presentation, whether the group $Q$ is trivial. This is impossible by the theorem of Adian \cite{Adian} and
Rabin \cite{Rabin}. The group $W_L$ acts properly and cocompactly on its Davis complex, which has dimension $\dim L+1=3$. So its virtual
cohomological dimension is at most three, and $\dim\bd W_L\le2$ by \cite{BM}. By Theorem \ref{thm:T}, $W_L$ is simply connected at infinity if and only
if $\bd W_L$ is simply connected. So the same argument proves Corollary \ref{cor:sci}.
\end{proof}

\begin{rem}
The bound on the dimension in Theorem \ref{thm:main} is optimal. If $G$ is one-ended and $\dim\bd G=1$, then $\bd G$ is never simply connected. Indeed, $\bd G$ is
a locally connected continuum, and a simply connected one-dimensional locally connected continuum is a dendrite, which has cut-points. But $\bd G$ has no
cut-points by \cite{Swarup}.
\end{rem}

\begin{rem}
For one-ended hyperbolic Coxeter groups the property $\pi_1(\bd W)=0$ is semi-decidable: there is a procedure which terminates if and only if
$\pi_1(\bd W)=0$. Indeed, let $L$ be the nerve of $W$. By Theorem \ref{thm:T}, $\pi_1(\bd W)=0$ if and only if the finitely many finitely presented groups
$\pi_1(L-\sigma)$ are all trivial, where $\sigma$ is a simplex of $L$ or $\sigma=\emptyset$. If they are trivial, then we find this out by enumerating, for each of
them, the elements of the normal closure of the relators, until all generators have appeared. If one of them is not trivial, then this search does not
terminate. By Theorem \ref{thm:main}, there is no procedure which terminates if and only if $\pi_1(\bd W)\neq0$.
\end{rem}

%\begin{rem}
%Our argument does not give any information about Epstein's question for $n\ge2$.
%\end{rem}

\medskip
\noindent\textbf{Use of AI tools.} The author used LLMs as a tool to improve
the exposition, check the arguments for mathematical errors, and to prepare the figures. The author has checked all the
content and takes full responsibility for it.

\bigskip
\noindent Panagiotis Tselekidis\\
Department of Mathematics, University of the Aegean, 83200 Karlovassi, Samos, Greece\\
\textit{E-mail address}: \texttt{ptselekidis@aegean.gr}

\end{document}